\documentclass[11pt]{article}
\usepackage[T1]{fontenc}
\usepackage{lmodern}
\usepackage[a4paper,margin=2.55cm]{geometry}
\usepackage{amsmath,amssymb,amsthm,mathtools,bm}
\usepackage{booktabs,array,enumitem}
\usepackage{microtype}
\usepackage{xcolor}
\usepackage{indentfirst}
\usepackage[numbers,sort&compress]{natbib}
\usepackage[hidelinks]{hyperref}
\usepackage{tikz}
\usetikzlibrary{arrows.meta,positioning}
\allowdisplaybreaks
\setlist[itemize]{leftmargin=2em,itemsep=0.18em,topsep=0.30em}
\setlist[enumerate]{leftmargin=2.35em,itemsep=0.22em,topsep=0.35em}

\newtheorem{theorem}{Theorem}[section]
\newtheorem{proposition}[theorem]{Proposition}
\newtheorem{lemma}[theorem]{Lemma}
\newtheorem{corollary}[theorem]{Corollary}
\theoremstyle{definition}

\theoremstyle{remark}
\newtheorem{remark}[theorem]{Remark}

\newcommand{\Zq}{\mathbb Z_q}
\newcommand{\one}{\mathbf 1}
\newcommand{\lmax}{\lambda_{\max}}
\newcommand{\ol}[1]{\overline{#1}}
\newcommand{\Spec}{\operatorname{Spec}}

\hypersetup{
  pdftitle={Sharp Four-Sided Hermitian Extremal Cases on Directed 4-Cycles and Unequal Blow-Ups},
  pdfauthor={Xianhao Meng, Jiaqi Zhang, Zhiyuan Zhang},
  pdfsubject={Hermitian adjacency matrices and arc-complement monotonicity},
  pdfkeywords={Hermitian adjacency matrix, arc-complement, directed 4-cycle, unequal blow-up, equitable quotient}
}

\title{Sharp Four-Sided Hermitian Extremal Cases\\on Directed 4-Cycles and Unequal Blow-Ups%
  \thanks{\textbf{Funding:} The research of all authors was supported by the
  Fundamental and Interdisciplinary Disciplines Breakthrough Plan of the
  Ministry of Education of China (JYB2025XDXM207). The third author was also
  supported by the National Science Foundation for Young Students of China
  (PhD candidate) (No.\ 125B2018).}}
\author{Xianhao Meng\textsuperscript{a}, Jiaqi Zhang\textsuperscript{a},
  Zhiyuan Zhang\textsuperscript{a,}\thanks{\textit{Corresponding author:}
  Zhiyuan Zhang (\href{mailto:jsam0331@163.com}{\nolinkurl{jsam0331@163.com}}).\endgraf
  \textit{Email addresses:}
  \href{mailto:xianhaomeng@163.com}{\nolinkurl{xianhaomeng@163.com}} (Xianhao Meng),
  \href{mailto:jiaqizhang@mail.nankai.edu.cn}{\nolinkurl{jiaqizhang@mail.nankai.edu.cn}} (Jiaqi Zhang),
  \href{mailto:jsam0331@163.com}{\nolinkurl{jsam0331@163.com}} (Zhiyuan Zhang).}\\[0.4em]
  {\small\itshape \textsuperscript{a}Center for Combinatorics and LPMC,
  Nankai University, Tianjin 300071, P.R.\ China}}
\date{}

\begin{document}
% Use a dagger for the funding note and an asterisk for correspondence.
\makeatletter
\let\original@fnsymbol\@fnsymbol
\def\@fnsymbol#1{\ifcase#1\or\ensuremath{\dagger}\or\ensuremath{*}\else
  \original@fnsymbol{#1}\fi}
\maketitle
\let\@fnsymbol\original@fnsymbol
\makeatother

\begin{abstract}
We study the effect of replacing an empty pair or a digon by a single arc on the largest Hermitian eigenvalues of a digraph and its arc-complement. On a directed four-cycle, fix one diagonal and a unit phase \(\zeta\ne1\). The two eigenvalues are nondecreasing for both admissible states of the chosen diagonal, every state of the other diagonal and both output orientations if and only if \(\lvert\operatorname{Re}\zeta\rvert\le 1/2\). We determine the equality cases. At \(\zeta=1\) both comparisons follow from the ordinary supports. We also characterize simultaneous switching to the two ordinary supports for phases of order at least four or of infinite order. For independent cells of orders \((a,b,c,b)\) in cyclic order, polarizing the diagonal between the first and third cells preserves both inequalities throughout the phase window if and only if \(a+c\ge 2b\). Finally, we classify all one-pair changes on four vertices that preserve strong connectivity on both sides and are nondecreasing for both the first- and second-kind matrices. Of the 312 labelled changes, 192 are diagonal polarizations and 120 are spectrally flat arc reversals.
\end{abstract}


\section{Introduction}\label{sec:intro}

The \textit{adjacency matrix} of an undirected graph is real, symmetric, and entrywise nonnegative.  For an undirected graph, a nonnegative Perron vector provides a way to compare adjacency spectral radii under local changes. The Kelmans transformation is one such operation that does not decrease the spectral radius~\cite{Csikvari2009,Csikvari2011}.  The adjacency matrix of a digraph need not be symmetric and may have nonreal eigenvalues. Hermitian adjacency matrices encode the two orientations of a single arc by conjugate unit weights~\cite{LiuLi2015,GuoMohar2017,Mohar2020}.  Abudayah, Alomari, and Sander subsequently placed these choices in the unified $\alpha$-Hermitian family used here~\cite{AbudayahAlomariSander2022}.  Switching equivalence, balance of gain graphs, and angle-dependent Hermitian adjacency spectra now form a new research area~\cite{HameedGermina2012,Mohar2016,Reff2012,KadyanBhattacharjya2023,YuGengZhou2023,HiguchiKubotaSegawa2024}.

Two difficulties arise when comparing a digraph with its arc-complement. First, since the Hermitian adjacency matrix is not entrywise nonnegative, its largest eigenvalue is not controlled by a nonnegative eigenvector and must not be confused with the spectral radius. Second, the arc-complement exchanges a nonedge with a digon and reverses a single arc; consequently, a local transformation that improves the original digraph may worsen its complement. This motivates us to seek a single transformation that controls both sides simultaneously. For each of $H$ and $M$, we compare the largest eigenvalue on both sides, giving four inequalities for the same change, which is the sense in which the operation is called \textit{four-sided}. Notice that Li and Yu~\cite{LiYu2022} showed that the second-kind matrix satisfies that \(M(\overline{D}) = J - I - M(D)\), placing the complement comparison in a natural definition.

Nordhaus-Gaddum type problem, originally introduced by Nordhaus and Gaddum~\cite{NordhausGaddum} through chromatic number inequalities, has developed into a central topic in extremal and spectral extremal graph theory (see~\cite{AouchicheHansen} for a survey). In the spectral graph theory, general bounds for the adjacency spectral radius were provided by Nikiforov~\cite{Nikiforov} and later improved by Csikv\'ari~\cite{Csikvari2009}. A conjecture recorded in~\cite{AouchicheEtAl} further suggested that complete split graphs attain the extremal value of \(\rho(G)+\rho(\overline{G})\); Liu~\cite{Liu2024} confirmed this for sufficiently large orders using graph limits, while Cheng and Weng~\cite{ChengWeng} resolved the exact maximum and extremal structures for all orders. Additional literature on this problem is available in~\cite{AMin1972,Ashraf_Tayfeh-Rezaie_2014,Chen_Guo_Li_Wang_2025,EINOLLAHZADEH2021235,HUANG2019336,Nosal1970}. These researches on undirected graphs also lead us to focus on a similar problem on digraphs.

Two related directions in the researches address different aspects of Hermitian adjacency matrices, which also attract us to this topic. Yuan, Wang, and Fan~\cite{YuanWangFan2021} derive an existence bound for the largest eigenvalue: after fixing a spanning tree, the remaining edges can be partially oriented so that the largest eigenvalue of $H$ is controlled by a matching polynomial. This research chooses an orientation globally rather than analyzing a fixed local update or its simultaneous effect on the arc-complement. Some other researchers study whether paired spectral data determine a mixed graph. Wang, Qiu, Qian, and Wang~\cite{WangQiuQianWang2020} consider the Gaussian pair \((\Spec H(D), \Spec(J - I - H(D)))\), while Ji, Wang, Wang, and Zhang~\cite{JiWangWangZhang2025} develop the Eisenstein counterpart in which \(J - I - M(D) = M(\overline{D})\) gives the second-kind arc-complement matrix. These questions focus on cospectral determination from full spectra, whereas the present work compares the order of the largest algebraic root under a prescribed local move on both \(D\) and its arc-complement.

Spectra and switching classes of mixed cycles, including four-cycles, have already been studied in the previous researches~\cite{GuoMohar2017,LiYu2022}, and the quotient method used later is standard in generalized joins. This paper focuses on a coupled local Nordhaus-Gaddum type problem that holds uniformly over the remaining diagonal state and some closed intervals.

Fix the directed cycle
\[
0\to1\to2\to3\to0.
\]
For $\varepsilon\in\{0,1\}$ and $\tau\in\{0,1,+,-\}$, let $D_{\varepsilon,\tau}$ have state $\varepsilon$ on the diagonal $02$ and state $\tau$ on the diagonal $13$.  Here $0$ denotes a nonedge, $1$ a digon, $+$ the arc $1\to3$, and $-$ the arc $3\to1$.  For $\sigma\in\{0\to2,2\to0\}$, let $D^{\sigma}_{\varepsilon,\tau}$ be obtained by replacing the $02$ state with the single arc $\sigma$.

\begin{figure}[t]
\centering
\begin{tikzpicture}[
  >=Stealth,
  v/.style={circle,draw,inner sep=1.5pt,font=\small},
  arc/.style={->,semithick},
  state/.style={densely dashed,gray},
  lab/.style={draw=none,rectangle,inner sep=1pt,font=\small},
  slabel/.style={draw=none,rectangle,inner sep=.5pt,font=\scriptsize,fill=white,fill opacity=.9,text opacity=1},
  scale=.86
]
\node[lab,rotate=90,font=\small\bfseries] at (-1.05,3.60) {original};
\node[lab,rotate=90,font=\small\bfseries] at (-1.05,.60) {arc-complement};

\begin{scope}[xshift=0cm,yshift=3.0cm]
\node[v] (a0) at (0,1.20) {$0$}; \node[v] (a1) at (1.55,1.20) {$1$};
\node[v] (a2) at (1.55,0) {$2$}; \node[v] (a3) at (0,0) {$3$};
\draw[arc] (a0)--(a1); \draw[arc] (a1)--(a2); \draw[arc] (a2)--(a3); \draw[arc] (a3)--(a0);
\draw[state] (a0)--node[pos=.23,slabel,above right] {$\varepsilon$} (a2);
\draw[state] (a1)--node[pos=.77,slabel,below right] {$\tau$} (a3);
\node[lab] at (.78,-.48) {$D_{\varepsilon,\tau}$};
\end{scope}

\begin{scope}[xshift=5.80cm,yshift=3.0cm]
\node[v] (b0) at (0,1.20) {$0$}; \node[v] (b1) at (1.55,1.20) {$1$};
\node[v] (b2) at (1.55,0) {$2$}; \node[v] (b3) at (0,0) {$3$};
\draw[arc] (b0)--(b1); \draw[arc] (b1)--(b2); \draw[arc] (b2)--(b3); \draw[arc] (b3)--(b0);
\draw[state] (b0)--node[pos=.23,slabel,above right] {$\sigma$} (b2);
\draw[state] (b1)--node[pos=.77,slabel,below right] {$\tau$} (b3);
\node[lab] at (.78,-.48) {$D^{\sigma}_{\varepsilon,\tau}$};
\end{scope}
\draw[->,thick] (2.05,3.60)--node[lab,above]{polarize $02$}(5.30,3.60);

\begin{scope}[xshift=0cm,yshift=0cm]
\node[v] (c0) at (0,1.20) {$0$}; \node[v] (c1) at (1.55,1.20) {$1$};
\node[v] (c2) at (1.55,0) {$2$}; \node[v] (c3) at (0,0) {$3$};
\draw[arc] (c1)--(c0); \draw[arc] (c2)--(c1); \draw[arc] (c3)--(c2); \draw[arc] (c0)--(c3);
\draw[state] (c0)--node[pos=.23,slabel,above right] {$c(\varepsilon)$} (c2);
\draw[state] (c1)--node[pos=.77,slabel,below right] {$c(\tau)$} (c3);
\node[lab] at (.78,-.48) {$\ol{D_{\varepsilon,\tau}}$};
\end{scope}

\begin{scope}[xshift=5.80cm,yshift=0cm]
\node[v] (d0) at (0,1.20) {$0$}; \node[v] (d1) at (1.55,1.20) {$1$};
\node[v] (d2) at (1.55,0) {$2$}; \node[v] (d3) at (0,0) {$3$};
\draw[arc] (d1)--(d0); \draw[arc] (d2)--(d1); \draw[arc] (d3)--(d2); \draw[arc] (d0)--(d3);
\draw[state] (d0)--node[pos=.23,slabel,above right] {$c(\sigma)$} (d2);
\draw[state] (d1)--node[pos=.77,slabel,below right] {$c(\tau)$} (d3);
\node[lab] at (.78,-.48) {$\ol{D^{\sigma}_{\varepsilon,\tau}}$};
\end{scope}
\draw[->,thick] (2.05,.60)--node[lab,above]{pivot}(5.30,.60);
\end{tikzpicture}
\caption{The four-sided comparison.  The boundary cycle is directed clockwise in the original digraphs and counterclockwise in their arc-complements.  Dashed diagonals carry four-state labels; $c$ exchanges $0$ and $1$ and reverses a single arc, while $\sigma$ denotes either orientation of the polarized diagonal.}
\label{fig:c4-family}
\end{figure}
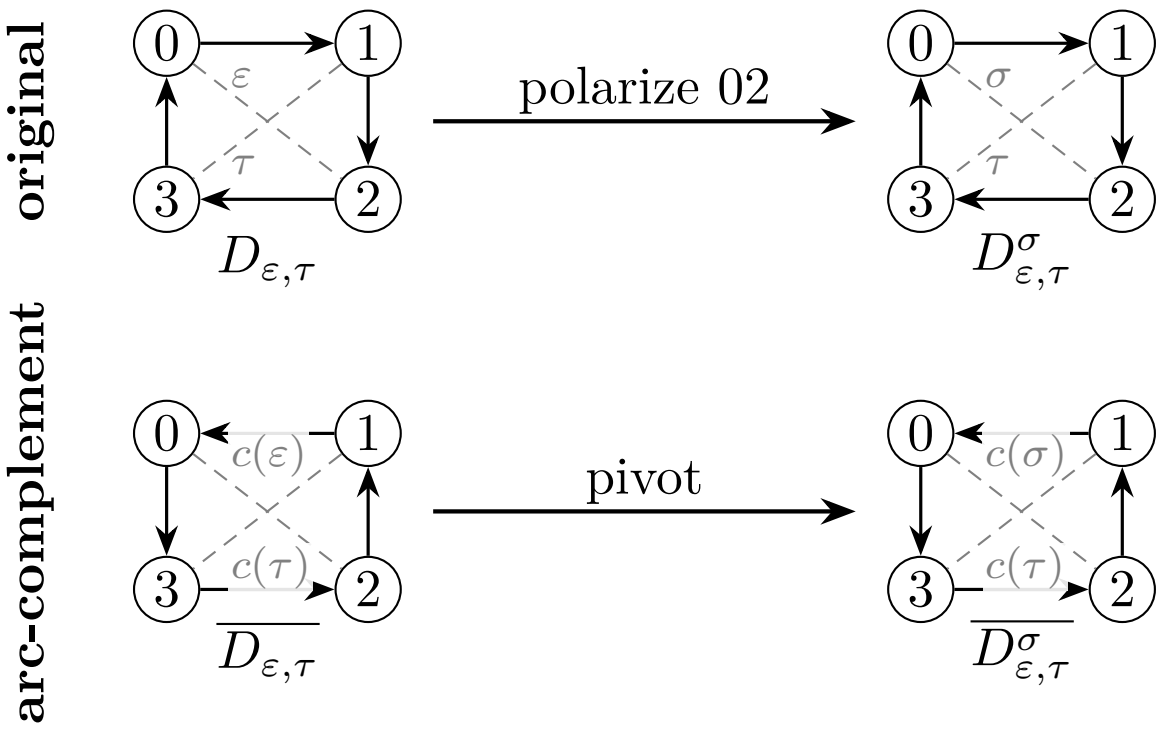

For a unit phase $\zeta$, let $H^\zeta(D)$ be the $\zeta$-Hermitian adjacency matrix defined in Section~\ref{sec:prelim}.  The following is the main result.

\begin{theorem}\label{thm:phase-c4}
Let \(\zeta=e^{i\theta}\), where \(0<\theta<2\pi\).  The following are equivalent:
\begin{enumerate}[label=(\roman*)]
\item for every $\varepsilon\in\{0,1\}$, $\tau\in\{0,1,+,-\}$, and output direction $\sigma$,
\[
\lmax\!\left(H^\zeta(D^\sigma_{\varepsilon,\tau})\right)
\ge
\lmax\!\left(H^\zeta(D_{\varepsilon,\tau})\right),
\]
\[
\lmax\!\left(H^\zeta(\ol{D^\sigma_{\varepsilon,\tau}})\right)
\ge
\lmax\!\left(H^\zeta(\ol{D_{\varepsilon,\tau}})\right);
\]
\item $\theta\in[\pi/3,2\pi/3]\cup[4\pi/3,5\pi/3]$.
\end{enumerate}
Both inequalities are strict whenever \(|2\cos\theta|<1\). When \(|2\cos\theta|=1\), equality holds on the original side if and only if \((\varepsilon,\tau)=(1,1)\), and on the arc-complement side if and only if \((\varepsilon,\tau)=(0,0)\).
\end{theorem}

The paper is organized as follows. Section \ref{sec:prelim} fixes notation. Section \ref{sec:barrier} treats simultaneous switching. We prove Theorem \ref{thm:phase-c4} in Section \ref{sec:c4-proof} and extend it to blow-ups in Section \ref{sec:regular-lift}. Section \ref{sec:enumeration} classifies the admissible monotone changes on four vertices. Appendices \ref{app:root-order} and \ref{app:unequal-certificates} contain the root comparisons.

\section{Preliminaries}\label{sec:prelim}

All digraphs considered in this paper are finite, loopless, and may contain digons.  For an unordered pair $\{x,y\}$ there are four states: empty, a digon, the single arc $x\to y$, or the single arc $y\to x$.  The loopless arc-complement $\ol D$ is defined at the ordered-arc level by
\[
xy\in A(\ol D)\quad\Longleftrightarrow\quad xy\notin A(D)
\qquad(x\ne y).
\]
Thus empty pairs and digons are exchanged, while a single arc is reversed.

Following the $\alpha$-Hermitian framework of~\citet{AbudayahAlomariSander2022}, for a unit complex number $\zeta$, $H^\zeta(D)$ is a matrix with zero diagonal and
\[
H^\zeta(D)_{xy}=\begin{cases}
1,&x\leftrightarrow y,\\
\zeta,&x\to y,\\
\ol\zeta,&y\to x,\\
0,&\{x,y\}\text{ is empty},
\end{cases}
\qquad x\ne y.
\]
The first- and second-kind matrices are
$H(D)=H^i(D)$ and $M(D)=H^\omega(D)$ respectively, where $\omega=\frac{1+i\sqrt3}{2}$.
In particular, $M(\ol D)=J-I-M(D)$,
since complement exchanges $0$ with $1$ and exchanges $\omega$ with $\ol\omega=1-\omega$.

For a Hermitian matrix $X$, it is well-known that all the eigenvalues of $X$ are real. Thus, let $\lmax(X)$ denote its largest eigenvalue. Note that $\lmax(X)$ might not be the same as the spectral radius of $X$, which is defined by $\max_{\lambda\in\Spec(X)}|\lambda|$. Two Hermitian matrices are \emph{switching equivalent} if they are related by diagonal unitary conjugation; switching preserves the full spectrum.

For a digraph $D$, write $\Gamma(D)$ for the ordinary support graph whose edges are the nonempty unordered pairs, let $A(\Gamma(D))$ be the adjacency matrix of $\Gamma(D)$. For a unit complex number $\zeta$, we call $D$ \emph{$\zeta$-ordinary-switchable} if there exists a diagonal unitary matrix $U$ satisfies
$U^*H^\zeta(D)U=A(\Gamma(D)).$

\section{Simultaneous ordinary-support switching}\label{sec:barrier}
In this section, we will show that a non-symmetric directed strongly connected graph $D$ whose arc-complement $\ol D$ is also strongly connected cannot be obtained while both $D$ and $\ol D$ are $\zeta$-ordinary-switchable, where $\zeta$ is a primitive $q$th root with $q\ge4$.

Suppose $\zeta$ is a primitive $q$th root and both $D$ and $\ol D$ are $\zeta$-ordinary-switchable. In each connected component of $\Gamma(D)$, multiply all entries of a switching matrix by a common unit scalar so that one chosen root entry is $1$.  Along every support edge, the switching equation then forces the ratio of the two endpoint entries to belong to $\langle\zeta\rangle$.  Propagation from the root shows that every entry in that component is a power of $\zeta$; isolated vertices may be assigned $1$.  Apply the same operation independently to $\Gamma(\ol D)$.  We may therefore choose labels $\alpha_x,\beta_x\in\Zq$ for the two switching matrices and put $p_x=(\alpha_x,\beta_x)\in \Zq^2$.  For each unordered pair in $D$, it satisfies
\begin{equation}\label{eq:phase-pair-condition}
\alpha_x=\alpha_y,
\quad\text{or}\quad
\beta_x=\beta_y,
\quad\text{or}\quad
p_x-p_y\in\{(1,-1),(-1,1)\}.
\end{equation}
Indeed, a digon in $D$ forces equal $\alpha$-labels, an empty pair in $D$ is a digon in $\ol D$ and forces equal $\beta$-labels, and a single arc gives the two opposite phase differences.

\begin{lemma}\label{lem:grid}
Let $q\ge4$.  A subset of $\Zq^2$ satisfying \eqref{eq:phase-pair-condition} for every pair lies in one row, lies in one column, or has at most three points. A three-point set of the last type can be normalized into
$\{(0,0),(1,-1),(0,-1)\}$ or $\{(0,0),(1,-1),(1,0)\}$.
\end{lemma}

\begin{proof}
If every pair shares a coordinate, two points in a common row but in distinct columns force every other point into that row, the column case is similar. Otherwise, translate a pair differing in both coordinates to $(0,0)$ and $(1,-1)$. A third compatible point can only be $(0,-1)$ or $(1,0)$, and for $q\ge4$ these two candidates are incompatible with each other.
\end{proof}

Based on Lemma \ref{lem:grid}, we will give an equivalent characterization of the digraph $D$, such that both $D$ and $\ol D$ are $\zeta$-ordinary-switchable.

\begin{theorem}\label{thm:ordinary-classification}
Let $\zeta$ be a primitive $q$th root with $q\ge4$. Then both $D$ and $\ol D$ are $\zeta$-ordinary-switchable if and only if one of the following conditions holds:
\begin{enumerate}
    \item[(i)] $D$ is symmetric.
    \item[(ii)] $V(D)=R\mathbin{\sqcup}P\mathbin{\sqcup}Q~(P,R\ne\varnothing)$, where every induced block is symmetric, all $P-Q$ pairs are empty, all $Q-R$ pairs are digons, and every $P-R$ pair is oriented from $P$ to $R$.
    \item[(iii)] $V(D)=R\mathbin{\sqcup}P\mathbin{\sqcup}Q~(P,R\ne\varnothing)$, where every induced block is symmetric, all $Q-R$ pairs are empty, all $P-Q$ pairs are digons, and every $P-R$ pair is oriented from $P$ to $R$.
\end{enumerate}

\end{theorem}

\begin{proof}
For necessity. Since both $D$ and $\ol D$ are $\zeta$-ordinary-switchable, we obtain switching-label pair $p_x$ for every $x\in V(D)$. Apply Lemma~\ref{lem:grid} to the switching-label pairs. One $\alpha$-row makes every support edge of $D$ a digon; one $\beta$-column does the same for $\ol D$.  Both cases give a symmetric digraph $D$. If exactly two distinct labels occur and they differ in both coordinates, translate and order them as \((0,0)\) and \((1,-1)\). Let \(R\) and \(P\) be their respective classes and then let \(Q=\emptyset\). All cross-pairs are single arcs from \(P\) to \(R\), and each class induces a symmetric digraph.

In what follows, we consider the three-point set. If it is normalized into $\{(0,0),\mkern-1mu(1,-1),\mkern-1mu(0,-1)\}$, let $R, P, Q$ be the corresponding vertex subset, respectively.
The pairwise differences force $P-Q$ empty, $Q-R$ digons, and arcs $P\to R$. Within one class, every pair is empty or digon.
The discussion of the remaining case $\{(0,0),(1,-1),(1,0)\}$ is similar and omitted herein.

For sufficiency. If $D$ is symmetric, then $H^\zeta(D)=A(\Gamma(D))$ and $H^\zeta(\ol D)=A(\Gamma(\ol D))$, which implies that both $D$ and $\ol D$ are $\zeta$-ordinary-switchable.

If $D$ is not symmetric, for case(ii) let
\[
U_x=\begin{cases}
1,&x\in Q\sqcup R,\\
\zeta,&x\in P,
\end{cases}\qquad\text{and}\qquad
V_x=\begin{cases}
1,&x\in Q\sqcup P,\\
\zeta,&x\in R,
\end{cases}
\]
then we obtain $U^*H^\zeta(D)U=A(\Gamma(D))$ and $V^*H^\zeta(\ol D)V=A(\Gamma(\ol D))$. The discussion of case(iii) is similar as that of case(ii), thus omitted herein.
\end{proof}

Consider the digraph $D$ described in case(ii) and case(iii) of Theorem \ref{thm:ordinary-classification}, it is straightforward to check that both $D$ and $\ol{D}$ are not strongly connected. Then we obtain the following corollary.

\begin{corollary}\label{thm:strong-barrier}
Let $\zeta$ be a primitive $q$th root with $q\ge4$. If both $D$ and $\ol D$ are $\zeta$-ordinary-switchable, and either $D$ or $\ol D$ is strongly connected, then $D$ is symmetric.
\end{corollary}

\begin{remark}
The same argument works when $\zeta$ has infinite order, with $\mathbb Z$ in place of $\Zq$. Hence, Corollary \ref{thm:strong-barrier} always works whenever $\operatorname{ord}(\zeta)\notin\{1,2,3\}$. Order three is an exception, the label set
$\{(0,0),(1,-1),(-1,1)\}\subset\mathbb Z_3^2$ which satisfies \eqref{eq:phase-pair-condition},
produces a cyclically oriented complete tripartite pattern. The directed triangle is the smallest example.
\end{remark}

\section{Proof of Theorem \ref{thm:phase-c4}}\label{sec:c4-proof}
In this section, we give the proof of Theorem \ref{thm:phase-c4}. Note that for every allowed state in Theorem \ref{thm:phase-c4}, the input, output, and both arc-complements are strongly connected and non-symmetric. Each digraph under consideration contains the directed boundary cycle, and its arc-complement contains the reverse cycle. For \(|2\cos\theta|\le1\), neither the input nor the output can be switched to its ordinary support simultaneously with its arc-complement. Indeed, switching preserves the product of the entries along any cycle of the support. The boundary cycle would require \(\zeta^4=1\), leaving only \(\zeta=\pm i\) in this proof. A nonempty diagonal then gives a triangle with product \(-1\) for a digon and \(\pm i\) for a single arc. If both diagonals are empty, apply the same argument to the arc-complement. We therefore compare the largest roots directly. Therefore, we list the Hermitian characteristic polynomials for all allowed states in Lemma \ref{lem:orbit-table}, through which we can compare their largest eigenvalues in Lemma \ref{lem:root-order}. For convenience, let $t=\zeta+\ol\zeta=2\cos\theta$.

\begin{lemma}\label{lem:orbit-table}
For every input digraph $D_{\varepsilon,\tau}$ in Theorem \ref{thm:phase-c4}, the transitions of characteristic-polynomial on $D_{\varepsilon,\tau}$ and its complement sides are
\[
\begin{array}{c|c|c}
(\varepsilon,\tau)&D_{\varepsilon,\tau}\to D_{\varepsilon,\tau}^\sigma&\ol{D_{\varepsilon,\tau}}\to\ol{D_{\varepsilon,\tau}^\sigma}\\ \hline
(0,0)&P_0\to P_2&P_3\to P_4\\
(0,1)&P_1\to P_4&P_1\to P_2\\
(0,+),(0,-)&P_2\to P_5&P_4\to P_5\\
(1,0)&P_1\to P_2&P_1\to P_4\\
(1,1)&P_3\to P_4&P_0\to P_2\\
(1,+),(1,-)&P_4\to P_5&P_2\to P_5
\end{array},
\]
where
\begin{align*}
P_0(x)&=(x^2-t^2)(x^2+t^2-4),~\qquad\qquad\qquad
P_1(x)=(x^2-x-t^2)(x^2+x+t^2-4),\\
P_2(x)&=x^4-5x^2-(t^3-2t)x-t^4+4t^2,\qquad
P_3(x)=((x-1)^2-t^2)(x^2+2x+t^2-3),\\
P_4(x)&=x^4-6x^2+(-t^3-2t^2+2t+4)x-t^4+4t^2-2t+1,\\
P_5(x)&=x^4-6x^2-2(t^3-2t)x-t^4+3t^2+1.
\end{align*}
\end{lemma}

\begin{proof}
Expand $\det(xI-H^\zeta(D_{\varepsilon,\tau}))$ and substitute $\zeta+\ol\zeta=t$ and $\zeta\ol\zeta=1$. The converse of digraph, the two output directions, arc-complement and vertices relabeling reduce all cases to the six displayed polynomials.
\end{proof}

We proceed by comparing the largest roots of the polynomials obtained in Lemma \ref{lem:orbit-table}.

\begin{lemma}\label{lem:root-order}
Let $\Lambda_j(t)$ denote the largest root of $P_j(x)$ for $j\in\{0,1,2,3,4,5\}$, respectively. If $|t|\le1$, then
\[
\Lambda_2>\Lambda_0,
\qquad
\Lambda_2>\Lambda_1,
\]
\[
\Lambda_4>\Lambda_1,
\qquad
\Lambda_4\ge\Lambda_3,
\]
\[
\Lambda_5>\Lambda_2,
\qquad
\Lambda_5>\Lambda_4.
\]
The only equality is $\Lambda_4=\Lambda_3$, occurring exactly at $t=\pm1$.
\end{lemma}

The proof of Lemma \ref{lem:root-order} is deferred to Appendix~\ref{app:root-order}, it uses polynomial comparisons and Bernstein basis. Now we are ready to give the proof of Theorem \ref{thm:phase-c4}.

\begin{proof}[Proof of Theorem~\ref{thm:phase-c4}]
For sufficiency. Since $\theta\in[\pi/3,2\pi/3]\cup[4\pi/3,5\pi/3]$, we have $|t|\le1$.  Lemmas~\ref{lem:orbit-table} and~\ref{lem:root-order} give every inequality and the equality statement.

For necessity. Suppose to the contrary that there exists $\theta\in(0,\pi/3)\cup(2\pi/3,4\pi/3)\cup(5\pi/3,2\pi)$. Then either $1<t<2$ or $-2\le t<-1$.  Choose $(\varepsilon,\tau)=(0,0)$ and consider the complement transition $P_3\to P_4$.  Since $\Lambda_3=1+|t|$,
\[
\Lambda_3=\begin{cases}
1+t,&1<t<2,\\
1-t,&-2\le t<-1.
\end{cases}
\]
For $1<t<2$,
\[
P_4(\Lambda_3)=-t(t-2)(t-1)(t+2)>0,
\qquad
P_4'(\Lambda_3)=3t^3+10t^2+2t-4>0.
\]
For $-2\le t<-1$,
\[
P_4(\Lambda_3)=t(t-2)^2(t+1)>0,
\qquad
P_4'(\Lambda_3)=-(t-2)(5t^2-2)>0.
\]
In both cases $P_4''(x)=12x^2-12>0$ for $x\ge \Lambda_3>2$.  Hence $P_4$ is positive and increasing on $[\Lambda_3,+\infty)$, which implies $\Lambda_4<\Lambda_3$, a contradiction.
\end{proof}

\begin{remark}
At $\theta=0$, one has $\zeta=1$, so the matrix does not distinguish a single arc from a digon. An empty-to-single change increases an entry of the adjacency matrix of the ordinary support graph, while a digon-to-single change leaves it unchanged. Hence both comparisons are non-decreasing. This isolated point is excluded from the nondegenerate interval statement. Consequently, on the full unit circle the complete set is
\[
\{\zeta=e^{i\theta}:\theta\in\{0\}\cup[\pi/3,2\pi/3]\cup[4\pi/3,5\pi/3]\}.
\]
\end{remark}

Taking \(\zeta=i\) and \(\zeta=e^{i\pi/3}\) in Theorem \ref{thm:phase-c4} gives the following corollary.

\begin{corollary}\label{cor:HM-c4}
For $H=H^{e^{i\pi/2}}$, all inequalities are strict.  For $M=H^{e^{i\pi/3}}$, the only equalities are the two cases showed in Theorem~\ref{thm:phase-c4}.
\end{corollary}

\section{Regular-cell blowups}\label{sec:regular-lift}
In this section, we extend the conclusion of Theorem \ref{thm:phase-c4} in terms of regular-cell blowups.
Let $D$ be a digraph with vertex set $\{0,1,2,3\}$ and let $R_0,\ldots,R_3$ be regular graphs.  Define $D[R_0,\ldots,R_3]$ by replacing vertex $i$ with the digon graph associated with $R_i$ and replacing relation between $i$ and $j$~$(0\leq i,j
\leq 3, i\not=j)$ by the corresponding complete bipartite relation between $R_i$ and $R_j$. We call $D[R_0,\ldots,R_3]$ a \emph{regular-cell blowup} of $D$.

\begin{proposition}\label{prop:unequal-quotient}
For $0\le j\le3$, let $R_j$ be an $r_j$-regular graph of order $m_j\ge1$.  Define the Hermitian matrices $B_D^\zeta$ and $\ol B_D^\zeta$ by
\[
(B_D^\zeta)_{jj}=r_j,
\qquad
(B_D^\zeta)_{jk}=\sqrt{m_jm_k}\,H^\zeta(D)_{jk}\quad(j\ne k),
\]
and
\[
(\ol B_D^\zeta)_{jj}=m_j-1-r_j,
\qquad
(\ol B_D^\zeta)_{jk}=\sqrt{m_jm_k}\,H^\zeta(\ol D)_{jk}\quad(j\ne k).
\]
Then
\[
\lmax\!\left(H^\zeta(D[R_0,\ldots,R_3])\right)=\lmax(B_D^\zeta)
\]
and
\[
\lmax\!\left(H^\zeta(\ol{D[R_0,\ldots,R_3]})\right)=\lmax(\ol B_D^\zeta).
\]
\end{proposition}

\begin{proof}
Let $\mathcal U$ be spanned by the four cell-indicator vectors $\one_{R_j}$ where $j\in\{0,1,2,3\}$.  Regularity makes $\mathcal U$ and $\mathcal U^\perp$ invariant.  In the orthonormal basis $m_j^{-1/2}\one_{R_j}$, the restriction to $\mathcal U$ is $B_D^\zeta$.  On $\mathcal U^\perp$, every intercell block is zero, so every eigenvalue of the restriction is at most $\max_j r_j$.  Since
\[
\lmax(B_D^\zeta)\ge\max_j(B_D^\zeta)_{jj}=\max_j r_j,
\]
the first equation follows.  Arc-complement replaces $R_j$ by its $(m_j-1-r_j)$-regular complement and $D$ by $\ol D$ between distinct cells.  The same argument proves the second equation.
\end{proof}

\begin{remark}
    Proposition \ref{prop:unequal-quotient} reduces a large order Hermitian matrix to a $4\times4$ Hermitian quotient matrix, which also keeps the largest eigenvalue. It simplifies the calculation when dealing with the Hermitian matrix of the regular-cell blowup.
\end{remark}

Let $G^0_m, G^1_m,G^2_m,G^3_m$ be $r$-regular graphs on the same number $m\ge1$ of vertices, they need not be mutually isomorphic. Write $\mathcal{G}(D):=D[G^0_m, G^1_m,G^2_m,G^3_m]$. Theorem \ref{thm:regular-digon-closure} can be considered as an extension of Theorem \ref{thm:phase-c4}, the definitions of $D_{\varepsilon,\tau}$ and $\sigma$ remain the same.

\begin{theorem}\label{thm:regular-digon-closure}
Let \(\zeta=e^{i\theta}\), where \(0<\theta<2\pi\)..  The following are equivalent:
\begin{enumerate}[label=(\roman*)]
\item for every $\varepsilon\in\{0,1\}$, $\tau\in\{0,1,+,-\}$, and output direction $\sigma$,
\[
\lmax\Big( H^\zeta (\mathcal{G}(D^\sigma_{\varepsilon,\tau}))\Big)
\ge
\lmax \Big(H^\zeta (\mathcal{G}(D_{\varepsilon,\tau}))\Big),
\]
\[
\lmax\Big( H^\zeta(\ol{\mathcal{G}({D^\sigma_{\varepsilon,\tau}})})\Big)
\ge
\lmax\Big( H^\zeta(\ol{\mathcal{G}({D_{\varepsilon,\tau}})})\Big);
\]
\item $\theta\in[\pi/3,2\pi/3]\cup[4\pi/3,5\pi/3]$.
\end{enumerate}
Both inequalities are strict whenever \(|2\cos\theta|<1\). When \(|2\cos\theta|=1\), equality holds on the original side if and only if \((\varepsilon,\tau)=(1,1)\), and on the arc-complement side if and only if \((\varepsilon,\tau)=(0,0)\).
\end{theorem}
\begin{proof}
According to Proposition~\ref{prop:unequal-quotient}, for any four-vertex digraph $D$, we have
\[
\lmax \Big(H^\zeta (\mathcal{G}(D))\Big)
=
r+m\lmax H^\zeta (D),
\]
\[
\lmax \Big(H^\zeta(\ol{\mathcal{G}({D})})\Big)
=
m-1-r+m\lmax H^\zeta(\ol D).
\]
Thus Theorem \ref{thm:phase-c4}(i) is equivalent to Theorem \ref{thm:regular-digon-closure}(i).
\end{proof}

Let $E_m$ denote the empty graph on $m$ vertices and write
$\mathcal B_{a,b,c}(D):=D[E_a,E_b,E_c,E_b]$. Clearly, $E_a,E_b,E_c$ are 0-regular graphs. In particular, we call that $\mathcal B_{a,b,c}(D)$ is an independent-cell blowup of $D$ with cell orders $(a,b,c,b)$.

\begin{theorem}\label{thm:unequal-independent}
Let $a,b,c$ be positive integers.  The following are equivalent.
\begin{enumerate}[label=(\roman*)]
\item For every $\zeta=e^{i\theta}$ with $|\cos\theta|\le\tfrac12$, every $\varepsilon\in\{0,1\}$, $\tau\in\{0,1,+,-\}$, and either output direction $\sigma$,
\[
\lmax H^\zeta\!\left(\mathcal B_{a,b,c}(D^\sigma_{\varepsilon,\tau})\right)
\ge
\lmax H^\zeta\Big(\mathcal B_{a,b,c}(D_{\varepsilon,\tau})\Big)
\]
and
\[
\lmax H^\zeta\!\left(\ol{\mathcal B_{a,b,c}(D^\sigma_{\varepsilon,\tau})}\right)
\ge
\lmax H^\zeta\!\left(\ol{\mathcal B_{a,b,c}(D_{\varepsilon,\tau})}\right).
\]
\item $a+c\ge2b$.
\end{enumerate}
\end{theorem}

\begin{proof}
For sufficiency, since $a+c\ge2b$, Lemma~\ref{lem:unequal-certificates} shows that the output characteristic polynomial is nonpositive at the largest input root for every state $(\varepsilon,\tau)$, either output orientation, and both the original
and arc-complement quotients of $\mathcal B_{a,b,c}$. Since a monic real-rooted polynomial is positive strictly to the right of its largest root, thus every required output root is at least the corresponding input root.

For necessity, suppose to the contrary that $a+c<2b$, take $\zeta=e^{i\pi/3}$ and $(\varepsilon,\tau)=(1,1)$.  Let $A$ be the corresponding quotient matrix of $H^\zeta\Big(\mathcal B_{a,b,c}(D_{\varepsilon,\tau})\Big)$.  In vertex order $0,2,1,3$, the leading principal minors of $2bI-A$ are
$2b,~4b^2-ac, ~b\bigl(8b^2-2b(a+c)-ac\bigr)$ and~$6b^3(2b-a-c)$, respectively.
They are all positive since $ac\le(a+c)^2/4<b^2$.  Hence $2bI-A\succ0$ and $\lambda:=\lmax(A)<2b$.

Let $q(x)$ be the quotient characteristic polynomial of $H^\zeta\Big(\mathcal B_{a,b,c}(D^\sigma_{\varepsilon,\tau})\Big)$.  The $(1,1)$ difference identity in Lemma~\ref{lem:unequal-certificates}, evaluated at $t=1$, gives
$q(\lambda)=abc(2b-\lambda)>0$.
Deleting vertex $0$ produces the same $3\times3$ principal submatrix of the input and output quotient, let its largest eigenvalue be $\rho$. Input interlacing gives $\rho\le\lambda$.  If the output eigenvalues are $\lambda_4\le\cdots\le\lambda_1$, output interlacing gives $\lambda_2\le\rho\le\lambda_1$.  Assume $\lambda_1\ge\lambda$, then $\lambda\in[\lambda_2,\lambda_1]$ and therefore $q(\lambda)\le0$, a contradiction.  Thus $\lambda_1<\lambda$, also a contradiction.
\end{proof}

\begin{corollary}\label{cor:unequal-HM}
The condition $a+c\ge2b$ is also necessary and sufficient if Theorem~\ref{thm:unequal-independent}(i) is required only for the first- and second-kind matrices $H$ and $M$.
\end{corollary}

\begin{proof}
Sufficiency is immediate.  The strict necessity witness in the preceding proof uses the second-kind phase $\zeta=e^{i\pi/3}$.
\end{proof}

\section{Four-sided monotonicity on four vertices}\label{sec:enumeration}
A digraph is \emph{strong-both} if it and its loopless arc-complement are strongly connected.
Call $D\rightsquigarrow D'$ a \emph{one-pair transition} if exactly one unordered vertex pair changes state.  It is \emph{strong-both weakly four-sided monotone} if $D,D',\ol D,\ol{D'}$ are strongly connected and the original-side and complement-side largest eigenvalues for both $H$ and $M$ are all nondecreasing.  Such a transition is \emph{nontrivial} if at least one of the four inequalities is strict, and \emph{flat} if all four are equalities.

\begin{proposition}\label{prop:exact-enum}
\begin{enumerate}[label=(\roman*)]
\item On four vertices there are $372$ strong-both labelled digraphs and $2256$ ordered one-pair transitions preserving the strong-both property.
\item Exactly $312$ of those transitions are weakly four-sided monotone.  Among them, $192$ are nontrivial and $120$ are flat.
\item Every nontrivial transition is isomorphic, as an ordered input-output pair, to a directed-4-cycle diagonal polarization from Theorem~\ref{thm:phase-c4}.  The $192$ nontrivial transitions form eight orbits, each with $24$ labelled members.
\item For every flat transition, particularly, all four characteristic polynomials are unchanged. The $120$ flat transitions are single-arc reversals and form five orbits, each with $24$ labelled members.
\end{enumerate}
\end{proposition}

\subsection{Counting the strong-both labelled digraphs on four vertices}\label{sub 6.1}

Suppose that $D$ is a strong-both digraph with four vertices. Let $F$ be the underlying graph of the subgraph induced by all the single arcs of $D$. Then we obtain the facts: at an $F$-degree-three vertex one or two single arcs leave the vertex; at an $F$-degree-two vertex the single arcs must be one in and one out; at an $F$-degree-one vertex the other two pairs are one empty and one digon; at an $F$-degree-zero vertex the digon degree is one or two. In what follows, we consider all the possible cases of $F$ .

{\bf{Case 1.}} $|E(F)|=0$. Then $F$ is empty, the digon support of $D$ has all degrees one or two, hence is $2K_2$, $P_4$ or $C_4$. Only the path is connected together with its complement, giving $12$ labelled graphs.

{\bf{Case 2.}} $|E(F)|=1$. Then $F$ contains exactly one edge, it forces a symmetric digon matching between its endpoints and the other two vertices. If the last pair is empty, the digon pair at the head of the single arc has no outgoing arc; if it is a digon, the same obstruction occurs in the complement.

{\bf{Case 3.}} $|E(F)|=2$. If $F$ contains exactly two disjoint edges, the remaining four symmetric pairs alternate empty/digon in $D$. Whatever the orientations, the singles are parallel between the digon-matching blocks in $D$ or $\ol D$, giving an outgoing cut.
If $F$ is $P_3$, according to the analyses mentioned above, the subgraph induced by all the single arcs of $D$ is exactly $x\to y\to z$. Suppose that the remaining vertex is $w$, the pairs $xz,yw$ have the same symmetric state, opposite to $xw,zw$. Thus the choice of the remaining vertex $w$, the permutation of the three vertex on the $3$-dipath and two symmetric assignments give $48$ labelled graphs.

{\bf{Case 4.}} $|E(F)|=3$. If F = $K_{1,3}$, each leaf is incident with one single arc. Of its two pairs with the other leaves, exactly one must be a digon. The graph of digons on the three leaves would then be $1$-regular, which is impossible.
If $F$ is $C_3$, then the subgraph induced by all the single arcs of $D$ must be a directed triangle. Notice that the number of digon pairs in the remaining three symmetric pairs is one or two, combining with the choices of the vertices of the directed triangle and two cycle directions, we obtain $48$ labelled graphs.
If $F$ is $P_4$, the subgraph induced by all the single arcs of $D$ is exactly $x\to y\to z\to w$. The pairs $xz$, $yw$  have the same symmetric state, opposite to $xw$. Thus the permutation of the four vertex on the $4$-dipath and two symmetric assignments give $48$ labelled graphs.

{\bf{Case 5.}} $|E(F)|=4$. If $F$ is a triangle with a pendant edge, then the subgraph induced by all the single arcs of $D$ must be a directed triangle with a pendant arc. Note that a triangle with a pendant edge has $12$ placements, combining with two cycle directions, two pendant directions and two choices of the leaf's digon neighbour, we obtain $96$ labelled graphs.
If $F$ is a four-cycle, then the subgraph induced by all the single arcs of $D$ must be a $4$-dicycle. Note that a four-cycle has three placements, combining with two directions and four diagonal assignments, we obtain $24$ labelled graphs.

{\bf{Case 6.}} $|E(F)|=5$. Then $F$ is $K_4\setminus e$, the two 2-dipaths are parallel in two orientations or opposed in two orientations, the closing arc has one choice in the parallel case and two in the opposed case. The missing pair is empty or a digon. Thus we obtain $72$ labelled graphs.

{\bf{Case 7.}} $|E(F)|=6$. Then $F$ is $K_4$, thus $D$ is a tournament on four vertices. Note that there is only one such strong four-vertex tournament up to isomorphism. Then we obtain $24$ labelled graphs.

Consequently, we obtain 372 strong-both labelled digraphs $D$. In what follows, we aim to calculate the number of all the ordered one-pair transitions preserving the strong-both property.

\subsection{The admissible graphs for empty to single transition}\label{sub 6.2}
First consider an empty pair $uv$ that is replaced by $u\to v$, suppose the input graph is $D$ and the output graph is $D'$, moreover, both $D$ and $D'$ are strong-both. Note that for a strong-both four-vertex digraph, every in- and outdegree lies in $\{1,2\}$. Therefore, the outside outdegree of $u$ and the outside indegree of $v$ in $D$ must both be one. Denote the other vertices $p,q$, without loss of generality, let $u\to p$.
Based on the unique outside arc entering $v$ comes from $p$ or from $q$, we then consider two routes.
In the coincident route, write
\[
u\to p,\quad p\to v,\quad
p\to u\ \text{if }\alpha=1,\quad
v\to p\ \text{if }\beta=1,\quad
q\to u\ \text{if }r=1,\quad
v\to q\ \text{if }s=1.
\]
In the crossed route, replace $p\to v$ by $q\to v$, denote $v\to q$ by $\beta$, and denote $v\to p$ by $s$. All four parameters are binary, and $\alpha+r\ge1$, $\beta+s\ge1$.

\begin{lemma}\label{lem:routes}
Under the hypothesis that every input $D$ and its output $D'$ are strong-both. In the coincident route the allowed outside relations are precisely the following:
\begin{itemize}
\item If $\alpha=\beta=0$, then $r=s=1$ and $pq$ is arbitrary.
\item If $\alpha=\beta=1$, then $r=s=1$ and $pq$ is empty.
\item If $\alpha=1,\beta=0$, then $s=1$; for $r=0$ the pair is $q\to p$, and for $r=1$ it is either empty or $q\to p$.
\item If $\alpha=0,\beta=1$, then $r=1$; for $s=0$ the pair is $p\to q$, and for $s=1$ it is either empty or $p\to q$.
\end{itemize}
In the crossed route, $pq$ must be $p\to q$, and the restrictions are exactly
\[
\alpha+r\ge1,\qquad \beta+s\ge1,\qquad r+s\ge1.
\]

\end{lemma}

\begin{proof}
In the coincident route, $p$ has indegree $1+\beta$ and outdegree $1+\alpha$ before $pq$ is chosen. Thus $p\to q$ is possible only if $\alpha=0$, and $q\to p$ only if $\beta=0$. The vertex $q$ requires at least one incoming and one outgoing arc. These requirements give the four alternatives in the statement. If $r=s=1$, the input $D$ contains $u\to p\to v\to q\to u$. If $r=0$ or $s=0$, the input $D$ consists of a directed triangle with a digon attachment. Adding the changed arc preserves strong connectivity of output $D'$.

Observe that $\ol D$ contains $\ol {D'}$, it remains to check the strong connectivity of $\ol {D'}$.
When $\alpha=\beta=0$, $\ol {D'}$ still contains a $4$-dicycle.
When $\alpha=\beta=1$, in $\ol {D'}$, $v\to u\to q\to v$ is a triangle and $p$ is attached to $q$ by a digon.
when $\alpha=1,\beta=0$, if $r=0$, $\ol {D'}$ contains the triangle $v\to p\to q\to v$ and the digon $uq$; if $r=1$, $\ol {D'}$ contains cycles $v\to u\to q\to v$ and $v\to p\to q\to v$. These are strong connected spanning subdigraphs. The discussion of the case that $\alpha=0,\beta=1$ is similar.

In the crossed route, since $D$ is strong connected, there exists a directed path from $p$ to $q$. Note that arcs $u\to q$ and $p\to v$ cannot be contained in $D$, thus the only possible directed path from $p$ to $q$ must be $p\to q$. If pair $pq$ is a digon, the degree budgets at $p,q$ would force $r=s=0$ and $\alpha=\beta=1$, then in $\ol{D'}$, $\{u,q\}$ has no outgoing arc. Thus $pq$ is a single arc $p\to q$. The return directed path from $q\to p$ is present exactly when $r+s\ge1$, via $q\to u\to p$ or $q\to v\to p$. If $r=s=1$, the input $D$ contains cycles $u\to p\to q\to u$ and $v\to p\to q\to v$.If \(r=0\), then \(s=\alpha=1\), and \(D\) contains the triangle \(v\to p\to q\to v\) together with the digon \(up\). If \(s=0\), then \(r=\beta=1\), and \(D\) contains \(u\to p\to q\to u\) together with the digon \(vq\). Either spanning subdigraph is strongly connected. Adding the changed arc preserves strong connectivity of output $D'$. In $\ol{D'}$, $v\to u\to q\to p\to v$ is a $4$-dicycle in all cases. Note that $\ol{D}$ contains $\ol{D'}$, we obtain that both $\ol{D}$ and $\ol{D'}$ are strong connected.
\end{proof}

We have worked out all the strong-both digraph $D$ and $D'$, where $D'$ is obtained by change an empty pair into a single arc. We proceed by checking the weakly four-sided monotone rule.

\begin{lemma}\label{lem:exclusion}
Among the empty-to-single transitions of Lemma~\ref{lem:routes}, a weakly four-sided monotone transition must have the coincident route with $\alpha=\beta=0$. Moreover, every admissible empty-to-single transition increases at least one of the original-side and
complement-side largest eigenvalues for $H$ strictly, so its reverse cannot be weakly four-sided monotone.
\end{lemma}

\begin{proof}
We divide the proof into two cases.

{\bf{Case 1.}} We consider all the conditions of coincident route obtained in Lemma~\ref{lem:routes}.

{\bf{Subcase 1.1.}} $\alpha=0, \beta=0$. Then $D$ contains a directed cycle $u\to p\to v\to q\to u$, where $uv$ is empty and $pq$ is arbitrary. Theorem~\ref{thm:phase-c4} supplies its strict two-sided $H$ improvement and four-sided sufficiency.

{\bf{Subcase 1.2.}} $\alpha=1, \beta=0, s=1$ and $r=0$. Then $D$ consists of a directed triangle with a digon attachment. Based on calculation, we obtain $\lambda_{\max}(H(D))=\sqrt{2+\sqrt3}$ and $\lambda_{\max}(H(\ol D))=2$, while the characteristic polynomials of $H(D')$ and $H(\ol{D'})$ are
\[
P_1(x)=x^4-5x^2-2x+2~\text{and}~
P_2(x)=x^4-5x^2+2x+2,~\text{respectively.}
\]
Since $P_1(2)<0$, the largest eigenvalue of $P_1$ is greater than $2$, which implies that $\lambda_{\max}(H(D'))> 2>\sqrt{2+\sqrt3}=\lambda_{\max}(H(D))$. Since $P_2(\sqrt{2+\sqrt3})>0$ and $P_2'(x)>0$ for $x\ge \sqrt{2+\sqrt3}$, the largest eigenvalue of $P_2$ is less than $\sqrt{2+\sqrt3}$, which implies that $\lambda_{\max}(H(\ol D))= 2>\sqrt{2+\sqrt3}>\lambda_{\max}(H(\ol{D'}))$. Thus one $H$ side strictly decreases and the other strictly increases.

{\bf{Subcase 1.3.}} $\alpha=0, \beta=1, s=0$ and $r=1$. Under this condition, $D$ and $\ol{D}$ are isomorphic to those of subcase 1.2, $D'$ and $\ol{D'}$ can be seen as the converse of those of subcase 1.2. Note that the operation of converse preserves the spectrum, so the discussion herein is omitted.

{\bf{Subcase 1.4.}} $\alpha=1, \beta=0$ and $r=s=1$. For convenience, let $\delta=1$ if $pq$ is $q\to p$, while $\delta=0$ if $pq$ empty. Based on calculation, the characteristic polynomials of $M(\ol D)$ and $M(\ol{D'})$ are
\[
P(x)=x^4-5x^2+(2+\delta)x+\delta~\text{and}~
Q(x)=P(x)+x+1-2\delta,~\text{respectively.}
\]
Put $\varphi=(1+\sqrt5)/2$. Since $P(\varphi)=\delta(\varphi+1)-3<0$, then $\lambda_{\max}(M(\ol D))> \varphi$. Combining $Q'(x)>0$ at $x\in [\varphi, +\infty)$ with the fact that $Q(x)$ is positive at $\lambda_{\max}(M(\ol D))$ since $\lambda_{\max}(M(\ol D))+1-2\delta>\varphi+1-2\delta>0$, we obtain $\lambda_{\max}(M(\ol D))>\lambda_{\max}(M(\ol {D'}))$.
Let $P_H(x)$ and $Q_H(x)$ be the characteristic polynomials of $H(D)$ and $H(D')$, respectively. By calculation, we obtain
\[
Q_H(x)-P_H(x)=-x(x+2)-\delta<0\qquad(x>0),
\]
which implies $\lambda_{\max}(H(D'))>\lambda_{\max}(H(D))$ and excludes the reverse transition.

{\bf{Subcase 1.5.}} $\alpha=0, \beta=1$ and $r=s=1$. Under this condition, $D, D', \ol D$ and $\ol{D'}$ can be seen as the converse of those of subcase 1.4. Note that the operation of converse preserves the spectrum, so the discussion herein is omitted.

{\bf{Subcase 1.6.}} $\alpha=\beta=r=s=1$.
The characteristic polynomials of $M(\ol D)$ and $M(\ol {D'})$ are
$$P(x)=x^4-4x^2+x+1~\text{and}~Q(x)=P(x)+x,~\text{respectively.}$$
It is straightforward to obtain that $P(\sqrt3)<0$, $Q(\sqrt3)>0$ and $Q'(x)>0$ for $x\ge\sqrt3$, which imply that $\lambda_{\max}(M(\ol D))>\sqrt{3}>\lambda_{\max}(M(\ol {D'}))$. Moreover, by calculation, we obtain $\lambda_{\max}(H(D'))=2>\sqrt{2}=\lambda_{\max}(H(D))$, again excluding the reverse transition.

{\bf{Case 2.}} We consider all the conditions of crossed route obtained in Lemma~\ref{lem:routes}.

{\bf{Subcase 2.1.}} $\alpha=\beta=1$ and $r=0$ or $s=0$. Based on calculation, we obtain that
$$\lambda_{\max}(M(\ol D))=\sqrt{3}>\sqrt{2}=\lambda_{\max}(M(\ol {D'})),$$
$$\lambda_{\max}(H(\ol D))=\sqrt{2}<\sqrt{2+\sqrt{2}}=\lambda_{\max}(H(\ol {D'})).$$
This gives a strict obstruction in each direction.

{\bf{Subcase 2.2.}} $\alpha=1, \beta=0, s=1$ and $r=0$. Based on calculation, we obtain that
$$\lambda_{\max}(H(D))=\sqrt{2+\sqrt{3}}>\lambda_{\max}(H(D')),$$
$$\lambda_{\max}(H(\ol{D'}))>2=\lambda_{\max}(H(\ol{D})).$$
Thus one $H$ side strictly
decreases and the other strictly increases.

{\bf{Subcase 2.3.}} $\alpha=0, \beta=1, s=0$ and $r=1$. Under this condition, $D$ and $\ol D$ are isomorphic to those of
subcase 2.2, $D'$ and $\ol{D'}$ can be seen as the converse of those of subcase 2.2.  Note that the operation of converse preserves the spectrum, so the discussion herein is omitted

{\bf{Subcase 2.4.}}
$r=s=1$. Let $d=\alpha+\beta$.
By calculation, let $p_d(x)$ and $q_d(x)$ be the characteristic polynomials of $H(D)$ and $H(D')$, respectively. Then we have
\[
p_d(x)=x^4-5x^2+2dx+2d(2-d),
\]
\[
q_d(x)-p_d(x)=(x-1)(2d-x-1).
\]
Similarly, let $\widetilde p_d(x)$ and $\widetilde q_d(x)$ be the characteristic polynomials of $H(\ol D)$ and $H(\ol{D'})$, respectively. Then we have
\[
\widetilde q_d(x)=x^4-(6-d)x^2+\frac{(d-1)(d-2)}2,
\]
\[
\widetilde q_d(x)-\widetilde p_d(x)
=2(2-d)x-d(3-d).
\]

For $d\le1$, $\lambda_{\max}(H(D))>\sqrt3$. Then $q_d(x)-p_d(x)<0$ when $x=\lambda_{\max}(H(D))$, it implies that $\lambda_{\max}(H(D'))>\lambda_{\max}(H(D))$. Moreover, we also obtain $\lambda_{\max}(H(\ol{D'}))\geq \sqrt{5}$, thus $\widetilde q_d(x)-\widetilde p_d(x)>0$ when $x=\lambda_{\max}(H(\ol{D'}))$, it implies that $\lambda_{\max}(H(\ol{D}))>\lambda_{\max}(H(\ol{D'}))$.

For $d=2$, $q_2(x)=(x-1)^3(x+3)$ has largest root $1$, while $p_2=x(x-1)(x^2+x-4)$ has largest root greater than $1$, it implies that $\lambda_{\max}(H(D))>\lambda_{\max}(H(D'))$. Notice that $\widetilde q_2(x)-\widetilde p_2(x)=-2$, then $\lambda_{\max}(H(\ol{D'}))>\lambda_{\max}(H(\ol{D}))$.
\end{proof}

\subsection{Other kinds of transitions}\label{other transitions}

\begin{lemma}\label{lem:cut}
If $K+u\to v$ and $K+v\to u$ are both strongly connected, then $K$ is strongly connected.
\end{lemma}
\begin{proof}
A cut without an outgoing arc in $K$ could be repaired by $u\to v$ only when it contains $u$ and omits $v$, and by the opposite arc only when it contains $v$ and omits $u$. These requirements cannot both hold.
\end{proof}

\begin{remark}\label{rem:cut}
According to Lemma \ref{lem:cut}, one may check that the admissible base graphs for an empty-to-digon transition and for a single-arc reversal are the same.
\end{remark}

Suppose that $D$ is an admissible base graphs for an empty-to-digon change, the change is on pair $u,v$. Then at both ends of this pair the outside indegree and outdegree are one. In the routing notation this is $\alpha+r=\beta+s=1$. Lemma~\ref{lem:routes} then leaves a directed cycle, a directed triangle with a digon attachment, or two parallel directed length-two paths with their common return arc. On each complement side these same forms give either a directed cycle, a directed triangle with a digon attachment, or two paths and a return arc, so their strong-both property also persists.

An empty-to-digon change on a triangle attachment exchanges the two $H$ roots $\sqrt{2+\sqrt3}$ and $2$. On the parallel-path graph it exchanges $\sqrt5$ with a strictly larger root of polynomial $x^4-6x^2-4x+1$.  For a cycle, if the other diagonal is empty, the two $H$ roots change from $(2,1)$ to $(\kappa,\kappa)$, where $\kappa$ is the largest root of $x^2+x-4$ and $1<\kappa<2$. A digon on the other diagonal follows by complement and reversal of the transition. If that diagonal is single, the roots $\sqrt5$ and $\xi$ are exchanged, where $\xi$ is the largest root of $x^4-6x^2+4x+1$ and $\xi<2<\sqrt5$. Thus, no empty-to-digon or digon-to-empty replacement is weakly four-side monotone.

A single-arc reversal on the triangle attachment exchanges the two $H$ roots, which lie on opposite sides of $2$. For a cycle, reversing the diagonal gives an isomorphic digraph. Moreover, when the other diagonal pair is single, both graphs are strong four-vertex tournaments. On the parallel-path graph, the input, output and both of their complements are all strong four-vertex tournaments. Note that there is only one such tournament up to isomorphism. These reversals therefore preserve all four complete characteristic polynomials.

\begin{remark}
Lemma~\ref{lem:exclusion} characterizes the improving empty-to-single
changes and excludes single-to-empty changes. Taking the arc-complement gives the same conclusion for digon-to-single changes and excludes single-to-digon changes.
\end{remark}

\subsection{Counting transitions preserving the strong-both property}\label{sub 6.4}
We first count the empty-to-single transitions, which preserve the strong-both property for both input and output digraph. Note that we can choose the outside neighbour $p$ in two ways. Recall the coincident and crossed routes of Lemma~\ref{lem:routes}. In the coincident route, the case $\alpha=\beta=0$ has four choices for $pq$, the case $\alpha=\beta=1$ has exactly one choice for $pq$ and each of the cases $\alpha=1, \beta=0$ and $\alpha=0, \beta=1$ gives three possible digraphs. There are eleven choices. In the crossed route, $r=s=1$ gives four choices of $\alpha,\beta$, each of the cases $r=1, s=0$ and $r=0, s=1$ gives two possible digraphs. There are eight choices. Note that there are six choices for the empty pair $uv$ and the single arc has two choices, we have $2(11+8)\cdot6\cdot2=456$ transitions. Complement gives the same count for digon-to-single transition, and the transitions single-to-empty and single-to-digon also has the same count.

For empty-to-digon transition, the condition $\alpha+r=\beta+s=1$ leaves six coincident and three crossed choices for each $p$, combining with the fact that there are six choices for the empty pair $uv$, we obtain $9\cdot2\cdot6=108$ transitions. Complement gives the same count for digon-to-empty transition. By Remark \ref{rem:cut}, the number of single reversal is $108\cdot2=216$. The total is $456\cdot4+108\cdot2+216=2256$.

The nontrivial weakly four-sided monotone transitions have a unique directed Hamilton cycle consisting of single arcs. There are six labelled directed 4-cycles, two choices of diagonal, two symmetric input states on it, four states on the other diagonal, and two output directions. Hence their number is $6\cdot2\cdot2\cdot4\cdot2=192$.
A second single-arc Hamilton cycle would need both diagonals, while the changed diagonal is symmetric in the input digraph. Thus the boundary cycle is unique. An automorphism of the ordered transition preserves this cycle and the oriented output diagonal, so no nonidentity rotation survives. Every orbit has $24$ members, and fixing the cycle and oriented diagonal leaves the two input states and four other-diagonal states, which yields eight orbits.

Consider the flat weakly four-sided monotone transitions, they are all single-arc reversal according to the discussion in subsection \ref{other transitions}. Note that there are $6\cdot2$ choices for the changed pair $uv$. Fix the $uv$, the cycle case gives four choices and the parallel-path case gives one choice. Combining with the complement, the number is $6\cdot2\cdot (4+1)\cdot 2=120$. The flat reversals comprise two orbits from a cycle with one single diagonal and the other empty or a digon, and three from the unique strong tournament, each orbit has $24$ members.

Therefore, the total number of weak four-sided monotone transitions is $192+120=312$.

\begin{proof}[Proof of Proposition \ref{prop:exact-enum}]
According to the whole analyses in subsections \ref{sub 6.1}, \ref{sub 6.2}, \ref{other transitions} and \ref{sub 6.4}, Proposition \ref{prop:exact-enum} is completely proved.
\end{proof}

\section{Concluding remarks}\label{sec:conclusion}

Among one-pair changes on four vertices that preserve strong connectivity of both the digraph and its arc-complement, the first- and second-kind matrices distinguish two types of monotone changes. All 192 labelled changes with a strict improvement are diagonal polarizations of a directed four-cycle. The remaining 120 are single-arc reversals that preserve all four characteristic polynomials. Thus requiring one strict improvement singles out the cycle construction.

For this construction the two comparisons extend to every unit \(\zeta\) with \(\lvert\operatorname{Re}\zeta\rvert\le 1/2\). Both are strict in the interior. At the boundary, equality holds on the original side exactly when both input diagonals are digons, and on the complement side exactly when both are empty. The only additional $\zeta$ that works uniformly is \(1\), at which a single arc and a digon have the same weight. The switching classification, together with a direct cycle-product check at order three, explains why a simultaneous reduction to ordinary support graphs is unavailable.

Replacing each vertex by a regular cell of the same order and degree multiplies both eigenvalue increments by the common cell order. For independent cells of orders \((a,b,c,b)\), the exact condition \(a+c\ge 2b\) shows that the two cells on the changed diagonal enter through their combined order. It would be natural to determine which four cell orders work when the two cells on the unchanged diagonal have different orders.

\appendix

\section{Proof of Lemma~\ref{lem:root-order}}\label{app:root-order}

\begin{proof}[Proof of Lemma~\ref{lem:root-order}]
We can check that
\[
\Lambda_0=\sqrt{4-t^2}\ge\sqrt3,
\qquad
\Lambda_1\le\varphi:=\frac{1+\sqrt5}{2},
\qquad
\Lambda_3=1+|t|.
\]
Indeed, the two positive roots of $P_1$ are
\[
\frac{1+\sqrt{1+4t^2}}2
\quad\text{and}\quad
\frac{-1+\sqrt{17-4t^2}}2.
\]
For $|t|\le1$, the first root is at most $\varphi$, while the second root is at most $(-1+\sqrt{17})/2<\varphi$.

Note that $P_2-P_0=-x\bigl(x-t(2-t^2)\bigr)$. Since $t(2-t^2)\le\frac{4\sqrt6}{9}<\sqrt3\le\Lambda_0$ for $t\in[-1,1]$, we have $P_2(\Lambda_0)<0$, which implies $\Lambda_2>\Lambda_0$. Moreover, $P_2-P_1=-x(t-2)(t^2-2)<0$ at every positive $x$ when $|t|\le1$, giving $\Lambda_2>\Lambda_1$.

To compare $P_4$ with $P_1$, let $s=(t+1)/2$. The coefficients follow by substituting \(t=2s-1\) and using
\[
 s^k=\sum_{j=k}^7 \frac{\binom jk}{\binom7k}\binom7j s^j(1-s)^{7-j}.
\]
Direct conversion to the degree-seven Bernstein basis gives
\[
P_4(\varphi)=\sum_{j=0}^7 b_j\binom7j s^j(1-s)^{7-j},
\]
where
\[
\begin{array}{rclcrcl}
b_0&=&1-\sqrt5,&&
 b_1&=&-\dfrac{2(1+2\sqrt5)}7,\\[1mm]
b_2&=&-\dfrac{39+\sqrt5}{21},&&
 b_3&=&\dfrac{2(-51+8\sqrt5)}{35},\\[1mm]
b_4&=&\dfrac{-109+29\sqrt5}{35},&&
 b_5&=&\dfrac{2(-27+10\sqrt5)}{21},\\[1mm]
b_6&=&\dfrac{-13+5\sqrt5}{7},&&
 b_7&=&-2.
\end{array}
\]
Every coefficient is negative, so $P_4(\varphi)<0$ and hence $\Lambda_4>\varphi\ge\Lambda_1$.

Then we consider $P_4$ and $P_3$.
\[
P_4(1+|t|)=\begin{cases}
-t(t-2)(t-1)(t+2)\le0,&0\le t\le1,\\
t(t-2)^2(t+1)\le0,&-1\le t\le0.
\end{cases}
\]
The equality holds when $t\in\{-1,0,1\}$. At $t=0$,
\[
P_4=(x-1)(x^3+x^2-5x-1),
\]
which has a root larger than $1$.  At $t=\pm1$,
\[
P_4(x,1)=(x-2)(x-1)(x^2+3x+1),
\]
\[
P_4(x,-1)=(x-2)(x+1)(x^2+x-3).
\]
Consequently $\Lambda_4\ge\Lambda_3$, with equality exactly at $t=\pm1$.

In what follows, we compare $P_4$ and $P_5$. Observe that
$$P_4(2)=-(t-1)(t+1)^3\ge0~~(-1\le t\le1),$$
$$P_4'(x)=4x^3-12x-t^3-2t^2+2t+4>0~~(x\ge2).$$
Thus $\Lambda_4\le2$.  On the other hand, the degree-four Bernstein identity
\[
P_5(2)
=-9(1-s)^4-48s(1-s)^3-54s^2(1-s)^2-s^4<0,
\]
which implies $\Lambda_5>2\ge\Lambda_4$.

Finally, let $E_t(x)=P_5-P_2=-x^2+1+t(2-t^2)x-t^2$.
Since $t(2-t^2)\le4\sqrt6/9<2\sqrt3$ for $t\in[-1,1]$, we have $E_t'(x)=-2x+t(2-t^2)<0$ for $x\ge\Lambda_0\ge\sqrt3$.
Therefore $E_t$ is strictly decreasing on this range. Moreover, by calculating, we obtain
\[
E_t(\Lambda_0)
=-3+t(2-t^2)\sqrt{4-t^2}\le-1.
\]
For $t\ge0$, the last bound follows from
\[
4-t^2(2-t^2)^2(4-t^2)=(t^4-4t^2+2)^2\ge0;
\]
for $t\le0$ it is immediate.  Since $\Lambda_2>\Lambda_0$, we have $P_5(\Lambda_2)=E_t(\Lambda_2)<0$, thus $\Lambda_5>\Lambda_2$.
\end{proof}

\section{Largest eigenvalue comparison for Theorem \ref{thm:unequal-independent}}\label{app:unequal-certificates}

\begin{lemma}\label{lem:unequal-certificates}
Let $a,b,c>0$, put $s=a+c\ge2b$, and let $t=\zeta+\ol\zeta\in[-1,1]$.  For every state $(\varepsilon,\tau)$, either output orientation $\sigma$, and both the original and arc-complement quotients of $\mathcal B_{a,b,c}$, the output characteristic polynomial is nonpositive at the largest input root.
\end{lemma}

\begin{proof}
For convenience, let $d=2-t^2\in[1,2]$.  Let $p(x)$ and $q(x)$ be the input and output quotient characteristic polynomials, respectively.  Denote the largest root of $p(x)$ by $\lambda$. Direct determinant expansion gives the following differences, where two output orientations give the same expressions.
\[
\begin{array}{c|c|l}
\multicolumn{3}{c}{\text{original side}}\\
\varepsilon&\tau&q(x)-p(x)\\ \hline
0&0&-acx(x-btd)\\
0&1&-ac(x^2-btdx+b^2(2t-1))\\
0&\pm&-ac(x^2-btdx+b^2(t^2-1))\\
1&0&-abc\,x(t-2)(t^2-2)\\
1&1&abc(2-t)(2b-dx)\\
1&\pm&abc(2-t)(bt-dx).
\end{array}
\tag{B.1}
\]
For the complement side it is convenient to put $y=x+1$,
\[
\begin{array}{c|c|l}
\multicolumn{3}{c}{\text{arc-complement side}}\\
\varepsilon&\tau&q(x)-p(x)\\ \hline
0&0&abc(2-t)(b(4-t^2)-dy)\\
0&1&-abc(2-t)d(y-b)\\
0&\pm&abc(2-t)(b(2+t-t^2)-dy)\\
1&0&-ac(y^2-b(2+td)y+b^2t(4-t^2))\\
1&1&-ac(y-b)(y-b(1+td))\\
1&\pm&-ac(y^2-b(2+td)y+b^2t(2+t-t^2)).
\end{array}
\tag{B.2}
\]

First consider the original side. When $\varepsilon=0$, let $M$ be the principal submatrix of $B_{D_{\varepsilon,\tau}}^\zeta$ on cells $0,1,2$, then we have
\[
\lambda
\ge\lmax(M)=\sqrt{b(a+c)}\ge\sqrt2\,b.
\tag{B.3}
\]
If $\varepsilon=0$ and $\tau=\pm$, reorder the cells as $\{0,2,1,3\}$ and let
\[
v=\frac{1}{\sqrt{2}}\begin{pmatrix}0\\ 0\\1\\-1\end{pmatrix},~~
w=\frac{1}{\sqrt{2}}\begin{pmatrix}\sqrt{ab}(\zeta-\ol{\zeta})\\ \sqrt{bc}(\ol{\zeta}-\zeta)\\0\\0\end{pmatrix},~~
u=\frac{w}{\|w\|}.
\]
One can check that $\|v\|^2=1, \|u\|^2=1$ and $ \|w\|^2\geq b^2(4-t^2)$. Note that $u$ and $v$ are orthogonal vectors. Then the associated two-dimensional compression of $B_{D_{\varepsilon,\tau}}^\zeta$ is
\[
Q=\begin{pmatrix}0&\|w\|\\ \|w\|&-\frac{bt}{2}\end{pmatrix}.
\]
Consequently,
\[
\lambda\ge\lambda_{\max}(Q)=-\frac{bt}{4}+\sqrt{\frac{b^2t^2}{16}+\|w\|^2}\ge\frac b4\bigl(\sqrt{64-15t^2}-t\bigr)\ge\frac32b.
\tag{B.4}
\]
For $(\varepsilon,\tau)=(1,\pm)$, the principal submatrix induced by cells $1,3$ gives $\lambda\ge b$.
It remains to calculate the bound for $(\varepsilon,\tau)=(1,1)$, the input polynomial is
\[
p(x)=x^4-(b^2+2bs+ac)x^2+bd(bs+2ac)x-acb^2(d^2-1).
\]
Let $r=2b/d$.  If $ac\ge r^2$, the principal submatrix induced by cells $0,2$ gives $\lambda\ge\sqrt {ac}\ge r$.  Otherwise $ac<4b^2/d^2$, notice that $s\ge2b$, we obtain
\begin{align*}
d^4p(r)&=b^2(4-d^2)(4b^2-2bsd^2+acd^2(d^2-1))\\
&\le b^2(4-d^2)(d^2-1)(acd^2-4b^2)
\le0.
\end{align*}
Hence in case $(\varepsilon,\tau)=(1,1)$
\[
\lambda\ge\frac{2b}{d}.
\tag{B.5}
\]

Then consider the complement side, let $\widehat B=B_{\ol{D}_{\varepsilon,\tau}}^\zeta+I$ and write $y=\lmax(\widehat B)$.  If $\varepsilon=0$, the principal submatrix induced by cells $0,2$ of $\widehat B$ is
\[
\begin{pmatrix}a&\sqrt{ac}\\ \sqrt{ac}&c\end{pmatrix},
\]
then $y\ge s\ge2b$.  If $\varepsilon=0$ and $\tau=0$, reorder the cells as $\{0,2,1,3\}$ and let
\[
v=\frac{1}{\sqrt{2}}\begin{pmatrix}0\\ 0\\1\\1\end{pmatrix},~~
u=\frac{1}{\sqrt{a+c}}\begin{pmatrix}\sqrt{a}\\ \sqrt{c}\\0\\0\end{pmatrix}.
\]
Then the associated two-dimensional compression of $\widehat B$ is
\[
R=\begin{pmatrix}s&t\sqrt{\frac{bs}{2}}\\ t\sqrt{\frac{bs}{2}}&2b\end{pmatrix}.
\]
Testing \(R\) at \((1,\pm1)^T/\sqrt2\) with the better sign and using \(s\ge2b\) gives
\[
 y\ge (s+2b)/2+|t|\sqrt{bs/2}\ge b(2+|t|).
\tag{B.6}
\]
If $\varepsilon=1$, reorder the cells as $\{0,2,1,3\}$ and let
\[
v=\begin{pmatrix}0\\ 0\\1\\0\end{pmatrix},~~
u=\frac{1}{\sqrt{a+c}}\begin{pmatrix}\sqrt{a}\ol{\zeta}\\ \sqrt{c}\zeta\\0\\0\end{pmatrix}.
\]
Then the associated two-dimensional compression of $\widehat B$ is
\[
K=\begin{pmatrix}\frac{a^2+c^2}{s}&\sqrt{bs}\\ \sqrt{bs}&b\end{pmatrix}.
\]
Thus
\[
y\ge b+\sqrt{bs}\ge(1+\sqrt2)b.
\tag{B.7}
\]
If $\varepsilon=1$ and $\tau=\pm$,
\[
v=\frac{1}{\sqrt{2}}\begin{pmatrix}0\\ 0\\1\\-1\end{pmatrix},~~
w=\frac{1}{\sqrt{2}}\begin{pmatrix}\sqrt{ab}(\zeta-\ol{\zeta})\\ \sqrt{bc}(\ol{\zeta}-\zeta)\\0\\0\end{pmatrix},~~
u=\frac{w}{\|w\|}.
\]
Then the associated two-dimensional compression of $\widehat B$ is
\[
J=\begin{pmatrix}\frac{a^2+c^2}{s}&-\|w\|\\-\|w\|&b(1-\frac{t}{2})\end{pmatrix}.
\]
Thus
\[
y\ge b\left[1+\frac{\sqrt{64-15t^2}-t}{4}\right]\ge\frac52b.
\tag{B.8}
\]

Now we are ready to check the signs in (B.1)--(B.2).  The following two polynomials are used repeatedly in later calculation,
\[
\psi(t)=1+(2-2\sqrt2)t+\sqrt2t^3>0~~\text{and}~~
h(t)=6t^3+4t^2-12t+5>0,
\tag{B.9}
\]
where $t\in[-1,1]$.
Consider in B.1. For $(0,0)$, bound (B.3) and
$\max_{[-1,1]}t(2-t^2)=\frac{4\sqrt6}{9}<\sqrt2$
give $\lambda-btd>0$.  The monic polynomials in $(0,1)$ and $(0, \pm)$  are increasing on the ranges in (B.3) and (B.4), respectively, and their values at $\sqrt2b$ and $3b/2$ are $b^2\psi(t)$ and $b^2h(t)/4$, respectively.  The row $(1,0)$ is strictly negative since $\lambda>0$ and $(t-2)(t^2-2)>0$. For $(1,1)$, bound (B.5) gives $2b-d\lambda\le0$. For $(1, \pm)$, $bt-d\lambda\le0$ since $\lambda\ge b$ and $d-t=(1-t)(t+2)\ge0$. Thus every difference in (B.1) is nonpositive at the largest input root.

It remains to analyze the signs in (B.2). For $(0,0)$,
\begin{align*}
dy-b(4-t^2)&\geq
b(2+|t|)(2-t^2)-b(4-t^2)\\&=b|t|(1-|t|)(|t|+2)\ge0,
\end{align*}
thus the row $(0,0)$ is nonpositive.  The next two follow from $y\ge2b$ and
\[
2(2-t^2)-(2+t-t^2)=(1-t)(t+2)\ge0.
\]
For $(1,0)$, the monic polynomial is increasing in $y\ge(1+\sqrt2)b$ and has value $b^2\psi(t)$ at the left endpoint. The row $(1,1)$ is strictly negative since $y\geq (1+\sqrt{2})b$ and $td\le4\sqrt6/9<\sqrt2$.
For $(1,\pm)$, the monic polynomial is increasing for $y\ge5b/2$ and has value $b^2h(t)/4$ there.  Hence every difference in (B.2) is also nonpositive at the largest input root.
\end{proof}

\section*{Declaration on the use of generative AI}
During this research and the preparation of the manuscript, the authors used OpenAI's GPT-6 to help check characteristic polynomial identities, explicit constants and intermediate arguments, work out local derivations, and refine the exposition of the proofs. The tool also assisted with drafting the abstract and conclusion and editing the English text. The authors are responsible for the mathematical claims and the final text.


\begin{thebibliography}{28}

\bibitem[Abudayah et~al.(2022)Abudayah, Alomari, and Sander]{AbudayahAlomariSander2022}
M.~A. Abudayah, O. Alomari, and T. Sander.
\newblock {Hermitian} adjacency matrices of mixed graphs.
\newblock \emph{European Journal of Pure and Applied Mathematics}, 15(3):841--855, 2022.

\bibitem[Amin and Hakimi(1972)]{AMin1972}
A.~T. Amin and S.~L. Hakimi.
\newblock Upper bounds on the order of a clique of a graph.
\newblock \emph{SIAM Journal on Applied Mathematics}, 22(4):569--573, 1972.

\bibitem[Aouchiche et~al.(2008)Aouchiche, Bell, Cvetkovic, Hansen, Rowlinson, Simic, and Stevanovic]{AouchicheEtAl}
M.~Aouchiche, F.~K. Bell, D.~Cvetkovi\'c, P.~Hansen, P.~Rowlinson, S.~K. Simi\'c, and D.~Stevanovic.
\newblock Variable neighborhood search for extremal graphs. 16. Some conjectures related to the largest eigenvalue of a graph.
\newblock \emph{European Journal of Operational Research}, 191(3):661--676, 2008.

\bibitem[Aouchiche and Hansen(2013)]{AouchicheHansen}
M.~Aouchiche and P.~Hansen.
\newblock A survey of Nordhaus--Gaddum type relations.
\newblock \emph{Discrete Applied Mathematics}, 161(4--5):466--546, 2013.

\bibitem[Ashraf and Tayfeh-Rezaie(2014)]{Ashraf_Tayfeh-Rezaie_2014}
F.~Ashraf and B.~Tayfeh-Rezaie.
\newblock Nordhaus--Gaddum type inequalities for Laplacian and signless Laplacian eigenvalues.
\newblock \emph{The Electronic Journal of Combinatorics}, 21(3):\#P3.6, 2014.

\bibitem[Chen et~al.(2025)Chen, Guo, Li, and Wang]{Chen_Guo_Li_Wang_2025}
Q.~Chen, J.-M.~Guo, W.-J.~Li, and Z.~Wang.
\newblock A conjecture on the Nordhaus--Gaddum product type inequality for Laplacian eigenvalue of a graph.
\newblock \emph{The Electronic Journal of Combinatorics}, 32(4):\#P4.37, 2025.

\bibitem[Cheng and Weng(2025)]{ChengWeng}
Y.-J.~Cheng and C.-w.~Weng.
\newblock Nordhaus--Gaddum inequality for the spectral radius of a graph of order $n$.
\newblock arXiv preprint \href{https://arxiv.org/abs/2506.11401}{arXiv:2506.11401}, 2025.

\bibitem[Csikv\'ari(2009)]{Csikvari2009}
P.~Csikv\'ari.
\newblock On a conjecture of {V}. {N}ikiforov.
\newblock \emph{Discrete Mathematics}, 309:4522--4526, 2009.

\bibitem[Csikv\'ari(2011)]{Csikvari2011}
P.~Csikv\'ari.
\newblock Applications of the {Kelmans} transformation: Extremality of the threshold graphs.
\newblock \emph{The Electronic Journal of Combinatorics}, 18(1):\#P182, 2011.

\bibitem[Einollahzadeh and Karkhaneei(2021)]{EINOLLAHZADEH2021235}
M. Einollahzadeh and M.~M.~Karkhaneei.
\newblock On the lower bound of the sum of the algebraic connectivity of a graph and its complement.
\newblock \emph{Journal of Combinatorial Theory, Series B}, 151:235--249, 2021.

\bibitem[Guo and Mohar(2017)]{GuoMohar2017}
K.~Guo and B.~Mohar.
\newblock {Hermitian} adjacency matrix of digraphs and mixed graphs.
\newblock \emph{Journal of Graph Theory}, 85(1):217--248, 2017.

\bibitem[Hameed~K. and Germina(2012)]{HameedGermina2012}
Shahul Hameed K and K.~A. Germina.
\newblock Balance in gain graphs---A spectral analysis.
\newblock \emph{Linear Algebra and its Applications}, 436(5):1114--1121, 2012.

\bibitem[Higuchi et~al.(2024)Higuchi, Kubota, and Segawa]{HiguchiKubotaSegawa2024}
Y.~Higuchi, S.~Kubota, and E.~Segawa.
\newblock On symmetric spectra of {Hermitian} adjacency matrices for non-bipartite mixed graphs.
\newblock \emph{Discrete Mathematics}, 347(5):113911, 2024.

\bibitem[Huang and Lin(2019)]{HUANG2019336}
X.~Huang and H.~Lin.
\newblock Signless Laplacian eigenvalue problems of Nordhaus--Gaddum type.
\newblock \emph{Linear Algebra and its Applications}, 581:336--353, 2019.

\bibitem[Ji et~al.(2025)Ji, Wang, Wang, and Zhang]{JiWangWangZhang2025}
Y.~Ji, W.~Wang, W.~Wang, and H.~Zhang.
\newblock Mixed graphs determined by their generalized {Hermitian} adjacency spectrum based on {Eisenstein} integers.
\newblock \emph{The Electronic Journal of Combinatorics}, 32(1):\#P1.56, 2025.

\bibitem[Kadyan and Bhattacharjya(2023)]{KadyanBhattacharjya2023}
M.~Kadyan and B.~Bhattacharjya.
\newblock Switching equivalence of {Hermitian} adjacency matrices of mixed graphs.
\newblock \emph{Australasian Journal of Combinatorics}, 85(3):228--247, 2023.

\bibitem[Li and Yu(2022)]{LiYu2022}
S.~Li and Y.~Yu.
\newblock {Hermitian} adjacency matrix of the second kind for mixed graphs.
\newblock \emph{Discrete Mathematics}, 345(5):112798, 2022.

\bibitem[Liu and Li(2015)]{LiuLi2015}
J.~Liu and X.~Li.
\newblock {Hermitian}-adjacency matrices and {Hermitian} energies of mixed graphs.
\newblock \emph{Linear Algebra and its Applications}, 466:182--207, 2015.

\bibitem[Liu(2024)]{Liu2024}
L.~Liu.
\newblock Graph limits and spectral extremal problems for graphs.
\newblock \emph{SIAM Journal on Discrete Mathematics}, 38(1):590--608, 2024.

\bibitem[Mohar(2016)]{Mohar2016}
B.~Mohar.
\newblock {Hermitian} adjacency spectrum and switching equivalence of mixed graphs.
\newblock \emph{Linear Algebra and its Applications}, 489:324--340, 2016.

\bibitem[Mohar(2020)]{Mohar2020}
B.~Mohar.
\newblock A new kind of {Hermitian} matrices for digraphs.
\newblock \emph{Linear Algebra and its Applications}, 584:343--352, 2020.

\bibitem[Nikiforov(2007)]{Nikiforov}
V.~Nikiforov.
\newblock Eigenvalue problems of Nordhaus--Gaddum type.
\newblock \emph{Discrete Mathematics}, 307(6):774--780, 2007.

\bibitem[Nordhaus and Gaddum(1956)]{NordhausGaddum}
E.~A. Nordhaus and J.~W. Gaddum.
\newblock On complementary graphs.
\newblock \emph{American Mathematical Monthly}, 63(3):175--177, 1956.

\bibitem[Nosal(1970)]{Nosal1970}
E.~Nosal.
\newblock Eigenvalues of graphs.
\newblock Master's thesis, University of Calgary, 1970.

\bibitem[Reff(2012)]{Reff2012}
N.~Reff.
\newblock Spectral properties of complex unit gain graphs.
\newblock \emph{Linear Algebra and its Applications}, 436(9):3165--3176, 2012.

\bibitem[Wang et~al.(2020)Wang, Qiu, Qian, and Wang]{WangQiuQianWang2020}
W.~Wang, L.~Qiu, J.~Qian, and W.~Wang.
\newblock Generalized spectral characterization of mixed graphs.
\newblock \emph{The Electronic Journal of Combinatorics}, 27(4):\#P4.55, 2020.

\bibitem[Yu et~al.(2023)Yu, Geng, and Zhou]{YuGengZhou2023}
Y.~Yu, X.~Geng, and Z.~Zhou.
\newblock The {$k$}-generalized {Hermitian} adjacency matrices for mixed graphs.
\newblock \emph{Discrete Mathematics}, 346(2):113254, 2023.

\bibitem[Yuan et~al.(2021)Yuan, Wang, and Fan]{YuanWangFan2021}
B.-J.~Yuan, Y.~Wang, and Y.-Z.~Fan.
\newblock On the largest eigenvalue of a mixed graph with partial orientation.
\newblock \emph{Linear Algebra and its Applications}, 627:150--161, 2021.

\end{thebibliography}
\end{document}